\documentclass{IEEEtran}
\usepackage{cite}
\usepackage{amsmath,amssymb,amsfonts}
\usepackage{algorithmic}
\usepackage{graphicx}
\usepackage{textcomp}
\def\BibTeX{{\rm B\kern-.05em{\sc i\kern-.025em b}\kern-.08em
    T\kern-.1667em\lower.7ex\hbox{E}\kern-.125emX}}
\usepackage{enumitem}
\usepackage{amsthm}
\usepackage{algorithm}
\newtheorem{lemma}{Lemma}
\newtheorem{asum}{Assumption}

\newtheorem{Definition}{Definition}
\newtheorem{theorem}{Theorem}

\newtheorem{rem}{Remark}
\newtheorem{cor}{Corollary}
\usepackage{mathtools}
\usepackage{makecell}
\usepackage{bm}
\usepackage{color}
\definecolor{myblue}{rgb}{0,0,0.5}
\definecolor{mygreen}{rgb}{0,0.5,0}
\definecolor{myred}{rgb}{0.5,0,0}
\allowdisplaybreaks
\begin{document}
\title{Distributed Optimization in Open Multi-Agent Systems with Directed Unbalanced Graphs}
\author{Meng Tao, Mauro Franceschelli, \IEEEmembership{Senior Member,~IEEE}, Yiheng Wei, \IEEEmembership{Senior Member,~IEEE}, and Jinde Cao, \IEEEmembership{Fellow,~IEEE}
\thanks{This work is supported by the China Scholarship Council (202406090226), the National Natural Science Foundation of China (62273092, 62576098), the National Key R\&D Project of China (2020YFA0714300), the Jiangsu Provincial Scientific Research Center of Applied Mathematics (BK20233002). }
\thanks{This work is partially supported by Fondazione di Sardegna with project “AISTech (Artificial Intelligence for Smart Technologies)”, call 2023, F23C25000310007 and project "Formal methods for Resiliency and Security in Networks of Systems (ReSNetS)" call STARTS 2025.}
\thanks{ Meng Tao and Yiheng Wei are with the School of Mathematics, Southeast University, Nanjing 211189, China (e-mail:
 230238460@seu.edu.cn; neudawei@seu.edu.cn). }
\thanks{Mauro Franceschelli is with DIEE, University of Cagliari, Cagliari, 09123, Italy (e-mail:mauro.franceschelli@unica.it).}
\thanks{Jinde Cao is with the School of Mathematics, Southeast University,
 Nanjing 211189, China, and also with the Purple Mountain Laboratories, Nanjing 211111, China (email: jdcao@seu.edu.cn).}}

\maketitle

\begin{abstract}
This paper investigates distributed optimization in open multi-agent systems over directed unbalanced graphs, where agent arrivals and departures change both the network membership and the global objective. We propose a push-pull algorithm, termed PP-OMAS, that combines warm-start initialization with departure compensation to accommodate membership changes while preserving gradient consistency. Using normalized error measures, the convergence analysis does not require a priori numerical upper bounds on the numbers of active agents or agents arriving or departing at each iteration. Under uniform graph regularity, we derive a sufficient convergence condition involving the stepsizes and consecutive network-size ratios, ensuring global linear convergence of the consensus and optimality errors to a bounded neighborhood. Numerical experiments on a sensor fusion problem illustrate the tracking performance under changing network membership and the benefits of warm-start initialization and departure compensation.
\end{abstract}


\section{Introduction}
\label{sec:introduction}
Distributed optimization enables a network of agents to minimize an aggregate objective through local computation and communication \cite{cao2013overview,nedic2009distributed, duchi2012dual}. Many established methods consider a fixed set of agents communicating over static or switching graphs v. In practical applications, however, agents may join or leave during operation, giving rise to open multi-agent systems (open MASs). Such systems arise in robotic swarms, smart grids, mobile sensor networks, and related applications \cite{Restrepo24,Miele25,galland2022fundamental,xue2022stability,ye2024,liu2025}. Changes in membership alter both the aggregate objective and the dimension of the stacked agent states, creating challenges beyond those encountered in networks with fixed membership.

Research on open MASs has addressed stability \cite{{xue2022stability},franceschelli2018proportional,franceschelli2020stability,Deplano24} and consensus \cite{amirkhani2022consensus,Oliva24,Hadj24,Dashti22}, with distributed optimization receiving increasing attention \cite{hsieh2021optimization,hayashi2023distributed,Deplan2025,sawamura2024distributed,open2025}. Existing online distributed optimization algorithms
\cite{hsieh2021optimization,hayashi2023distributed,sawamura2024distributed}
mainly provide regret-based guarantees, while topology-aware methods
\cite{hsieh2021optimization,hayashi2023distributed,Deplan2025} are
restricted to undirected networks. To ensure finite-time global
information propagation in open networks, \cite{hsieh2021optimization,hayashi2023distributed} additionally
assume jointly vertex-connected graphs, i.e., the union graph over any
fixed time window satisfies a high-order vertex-connectivity condition,
which implicitly requires sufficiently slow network evolution.

Directed and unbalanced communication introduces additional difficulties because standard consensus updates may assign unequal weights to local information \cite{yan2022}. Existing approaches address this issue through correction or balancing mechanisms \cite{zhu2018continuous,yue2021distributed} and the push-pull framework \cite{pu2020pushpull,xi2019push, nguyen2023accelerated}. For open MASs over strongly connected unbalanced graphs, the analysis in \cite{sawamura2024distributed} uses prescribed upper bounds on the numbers of active, arriving, and departing agents. In practice, future membership changes may depend on autonomous participation and changing resource availability, making these numerical bounds difficult to specify in advance. This motivates a convergence analysis that does not rely on such prescribed population bounds.

Taken together, directed and unbalanced communication, the dimensionality issues induced by dynamic membership, and the stringent requirements on network size pose substantial technical challenges for algorithm design in open MAS. Motivated by these challenges, our main contributions are:
\begin{table*}[htb]
    \caption{Comparison of PP-OMAS with existing distributed optimization in discrete-time dynamic open MAS.}
    \centering
    \small
    \begin{tabular}{ccccc}
        \hline
        \text { [Ref.] }    & \makecell{Problem assumption} & \makecell{Network assumption} & \makecell{Additional assumptions} &\makecell{Convergence rate} \\
        \hline

        \multicolumn{5}{c}{\textbf{Distributed Online Optimization}}\\
        \hline

        \cite{hsieh2021optimization}    & \makecell{$ f$ Lipschitz + Convex \\Constrained }      & Undirected &  \makecell{Bounded delay\\population-ratio bound} & Sublinear  \\
        \cite{hayashi2023distributed}       &   \makecell{$ f$ Lipschitz + Convex\\Constrained  }      & \makecell{Undirected\\Jointly vertex connected} &  \makecell{Cumulative population/\\churn bounds} & Sublinear(regret)  \\
        \cite{Deplan2025}             &  \makecell{l.s.c + Convex \\Unconstrained}& \makecell{Undirected\\ connected} &   \makecell{Bounded arrival/shift\\ Bounded departure rate\\paracontractivity} & Linear(neigh.)   \\
        \cite{sawamura2024distributed}        &  \makecell{$ f$ Lipschitz + Convex\\Constrained  }      & \makecell{Directed+Unbalanced\\Strongly connected} &  \makecell{Bounded churn\\Slater condition} &Sublinear(regret)  \\

        \hline
        \multicolumn{5}{c}{\textbf{Distributed Optimization}}\\
        \hline

        \cite{open2025}        &  \makecell{$\nabla f$ Bounded + Strongly convex\\ Bounded domain  }      & \makecell{Undirected\\Strongly connected} &  \makecell{Bounded arrival/shift\\ Bounded gradient} &Asymptotic \\
        \makecell{Ours}              &  \makecell{$\nabla f$ Lipschitz + Strongly convex\\Unconstrained} & \makecell{Directed+unbalanced\\Strongly connected}& \makecell{Bounded perturbations\\ Network-size ratio bound\\Uniform graph regularity}  &Linear(neigh.) \\
        
        \hline
    \end{tabular}\\
    \footnotesize{l.s.c. = lower semicontinuous; neigh. = neighborhood.}
    \label{tab1}
\end{table*}

\begin{enumerate}
    \item[(1)] We propose PP-OMAS, a distributed optimization
    algorithm for open MASs over directed unbalanced graphs.
    Built on the classical push--pull framework, PP-OMAS
    incorporates warm-start initialization and departure
    compensation.
    Strong connectivity is required only for the regular
    communication graphs. During sequential departures,
    intermediate graphs need not be strongly connected,
    but each departing agent must have an available
    out-neighbor to transmit its correction term.

    \item[(2)]
    Compared with~\cite{sawamura2024distributed}, we introduce normalized error measures and establish a uniform comparison system without using prescribed numerical upper bounds on the numbers of active, arriving, or departing agents. The analysis instead relies on uniform graph regularity, bounded open-event perturbations, and a lower bound on the ratio of consecutive network sizes.

    \item[(3)]
    We establish global linear convergence of the consensus and optimality errors to a bounded neighborhood and characterize the error bound in terms of the open-event perturbations. Numerical simulations evaluate the performance under different network-size variations and illustrate the roles of warm-start initialization and departure compensation.
\end{enumerate}

    A comprehensive comparison between PP-OMAS and existing distributed optimization algorithms for open MAS is presented in Table \ref{tab1}.
This paper is organized as follows. Section~\ref{II} provides an overview of the distributed optimization problem (DOP) in open MAS. Section~\ref{III} details the design rationale of the proposed PP-OMAS algorithm. In Section~\ref{IV}, we offer a rigorous theoretical analysis of its bounded convergence properties. Section~\ref{V} reports simulation results that demonstrate the effectiveness of the proposed algorithm. Finally, Section~\ref{VI} concludes the paper and outlines future work.
\section{Distributed Optimization in Open MAS}\label{II}

We study a network consisting of a time-varying set of agents \( \mathcal{V}_k \), where both the number of agents and the communication topology may change over time. Our objective is to design a distributed algorithm enabling all agents to collaboratively solve the following global optimization problem using only local information exchange:
\begin{equation}\label{eq1}
\min_{x\in\mathbb{R}^p} \mathbf{f}_k(x) :=   \tfrac{1}{n_k}\textstyle\sum_{i\in \mathcal{V}_k} f_i(x),k=0,1,2,\dots
\end{equation}
where each agent \( i \) has access only to its local objective function \( f_i: \mathbb{R}^p \to \mathbb{R} \) and does not possess direct knowledge of the objectives of other agents. 

Unlike traditional MAS, in the Open MAS setting, the agent set \( \mathcal{V}_k \) varies over time because agents may join or leave the network, and the optimization objective function \( \mathbf{f}_k(x) \) evolves over time, leading to a time-varying global optimum \( x_k^* \). Traditional static optimization methods are often unsuitable in this context, necessitating the development of optimization strategies that can adapt to time-varying objectives.

The underlying communication topology of the system is represented by a time-varying directed graph \( \mathcal{G}_k = (\mathcal{V}_k, \mathcal{E}_k) \), where \( \mathcal{V}_k \) is the set of active agents at time \( k \) with $n_k=|\mathcal{V}_k|$, and \( \mathcal{E}_k \subseteq \mathcal{V}_k \times \mathcal{V}_k \) denotes the communication links between them. If there exists a directed edge \( (j, i) \in \mathcal{E}_k \), agent \( i \) can receive information from agent \( j \) at time \( k \). In this case, \( j \) is called an in-neighbor of \( i \), while \( i \) is an out-neighbor of \( j \). Accordingly, for any \( i \in \mathcal{V}_k \), the in-neighbor set is defined as
\(
\mathcal{N}_{i,k}^{\text{in}} = \{ j \in \mathcal{V}_k | (j, i) \in \mathcal{E}_k \},
\)
while the out-neighbor set is given by
\(
\mathcal{N}_{i,k}^{\text{out}} = \{ j \in \mathcal{V}_k | (i, j) \in \mathcal{E}_k \}.
\)
We further define the in-degree and out-degree of agent \( i \) at time \( k \) as
$d_{i,k}^{\text{in}} = |\mathcal{N}_{i,k}^{\text{in}}|, \quad d_{i,k}^{\text{out}} = |\mathcal{N}_{i,k}^{\text{out}}|.$

A strongly connected graph is a directed graph in which there is a directed path from every vertex to every other vertex. A directed spanning tree is an acyclic directed subgraph that contains all vertices of the original graph, where all nodes except the root (the unique vertex with zero in-degree) have exactly one incoming edge.
Let \( \mathcal{A}_k \) be the adjacency matrix of the graph \( \mathcal{G}_k \), where \( \mathcal{A}_k(i, j) = 1 \) if \( (j, i) \in \mathcal{E}_k \) and \( 0 \) otherwise. Define the in-degree matrix as $D_k^{\text{in}} = \text{diag}\{d_{1,k}^{\text{in}},d_{2,k}^{\text{in}},
\dots,d_{n_k,k}^{\text{in}}\}$ and the out-degree matrix as $D_k^{\text{out}} = \text{diag}\{d_{1,k}^{\text{out}},d_{2,k}^{\text{out}},\dots,d_{n_k,k}^{\text{out}}\}$.


\begin{Definition}\label{def1}[Agent Set Dynamics in Open Networks]
The active agent set $\mathcal{V}_k$ evolves into
$\mathcal{V}_{k+1}$ through agent arrivals and departures. We define the sets of arriving, departing, and remaining agents as $\mathcal{V}_k^A = \mathcal{V}_{k+1} \setminus \mathcal{V}_k$, $\mathcal{V}_k^D = \mathcal{V}_k \setminus \mathcal{V}_{k+1}$, and $\mathcal{V}_k^R = \mathcal{V}_k \cap \mathcal{V}_{k+1}$.
\end{Definition}
This decomposition formally characterizes the topological evolution in open MAS. At time $k+1$, $\mathcal{V}_{k+1}$ is expressed as
\(\mathcal{V}_{k+1}= \mathcal{V}_k\setminus \mathcal{V}_k^D\cup \mathcal{V}_k^A\). We require $V_k^R$ to be non-empty.
\section{Proposed Algorithm}\label{III}
In this section, we introduce the PP-OMAS Algorithm in Algorithm~\ref{al1}, and describe its operating principles in detail. 

At time $k$, each agent \( i \in \mathcal{V}_k \) maintains a local copy \( x_{i,k} \in \mathbb{R}^p \) of the decision variable and a gradient tracking variable \( \tilde{y}_{i,k} \in \mathbb{R}^p \) for tracking the aggregate gradient information. Unlike a static network, an open network requires local topology
information to be updated whenever the topology changes. Before the next
transmission, each active agent updates its current out-neighbor set
through the underlying communication layer and thus locally determines
its current out-degree. In Step (U2), each agent \(j\) sends the pre-normalized value \((d_{j,k}^{\mathrm{out}}+1)^{-1}y_{j,k}\) to each of its current out-neighbors, allowing agent \(i\) to update \(\widetilde y_{i,k+1}\) without knowing the out-degrees of its in-neighbors.

\begin{algorithm}
\small
\caption{Push-Pull in Open MAS (PP-OMAS) }
\label{al1}
\begin{algorithmic}[1]
\STATE \textbf{Input:} For each \(i\in\mathcal{V}_0\): initial state \(x_{i,0}\); set \(\tilde{y}_{i,0}=y_{i,0}=\nabla f_i(x_{i,0})\).
 Step sizes \(\{\alpha_i>0\}\); initial communication matrices \(\mathbf{R}_0\) (row-stochastic) and \(\mathbf{C}_0\) (column-stochastic).

\FOR{\(k=0,1,2,\ldots\)}
    \STATE \textbf{-Local updates-} For each node \(i\in\mathcal{V}_k\)
    \begin{enumerate}[label=\textbf{(U\arabic*)}]
        
        \item Update decision variables \(x_{i,k+1}\)
        \[
        x_{i,k+1}=
      \textstyle\sum_{j\in \mathcal{N}_{i,k}^{\text{in}}\cup \{i\}}
      \tfrac{1}{d_{i,k}^{\text{in}}+1}\bigl(x_{j,k}-\alpha_j y_{j,k}\bigr).
        \]
        \item Update gradient tracking variables \(\tilde{y}_{i,k+1}\)
        \begin{equation*}
            \begin{aligned}
                \tilde{y}_{i,k+1}
        &= \textstyle\sum_{j\in \mathcal{N}_{i,k}^{\text{in}}\cup \{i\}}
           \tfrac{1}{d_{j,k}^{\text{out}}+1}\,y_{j,k}\\&+\nabla f_i\bigl(x_{i,k+1}\bigr)-\nabla f_i\bigl(x_{i,k}\bigr).
            \end{aligned}         
        \end{equation*}
    \end{enumerate}



      \STATE \textbf{Nodes   leave in \((k,k+1]\)-}Set
$\mathcal V_k^D=\{l_1,\ldots,l_{m_k}\}$, $\mathcal V_k^{(0)}=\mathcal V_k$ and
$y_{i,k+1}^{(0)}=\widetilde y_{i,k+1}$.
For $s= 1,\ldots,m_k$
\begin{enumerate}[label=\textbf{(E\arabic*)}]
        \item Calculate the gradient error
         \[
    \delta_{l_s,k+1}^{(s)}
    =
    \nabla f_{l_s}(x_{l_s,k+1})
    -
    y_{l_s,k+1}^{(s-1)}.
    \]

        \item  For every
    $i\in\mathcal V_k^{(s-1)}\setminus\{l_s\}$,
        \[
    y_{i,k+1}^{(s)}
    =
    \begin{cases}
    y_{i,k+1}^{(s-1)}
    -
    \tfrac{\delta_{l_s,k+1}^{(s)}}
    {d_{l_s,k}^{\rm out,(s-1)}},
    &
    i\in\mathcal N_{l_s,k}^{\rm out,(s-1)},\\[2mm]
    y_{i,k+1}^{(s-1)},
    & \text{otherwise}.
    \end{cases}
    \]   

      \end{enumerate}
      
      $\mathcal V_k^{(s)}
    =
    \mathcal V_k^{(s-1)}\setminus\{l_s\}$
    
Set
$y_{i,k+1}=y_{i,k+1}^{(m_k)}$
for all $i\in\mathcal V_k^R$.
      
      \STATE \textbf{-Nodes join sequentially in \((k,k+1]\)-} For \(l\in \mathcal{V}_k^A\)
      \begin{enumerate}[label=\textbf{(S\arabic*)}]
         \item Initialize\\
         \(
         x_{l,k+1}=x_{j,k+1}, j\in \mathcal{N}_{l,k+1}^{\text{in}},\quad y_{l,k+1}=\nabla f_l(x_{l,k+1}).
         \)  
      \end{enumerate}
\ENDFOR
\end{algorithmic}
\end{algorithm}
Here, $\mathcal N_{l_s,k}^{\rm out,(s-1)}$ denotes the out-neighbor set of node $l_s$ in the current communication graph immediately before its departure, and
$d_{l_s,k}^{\rm out,(s-1)}
=|\mathcal N_{l_s,k}^{\rm out,(s-1)}|$.
When a node leaves, one generally has
$\widetilde y_{l,k+1}\neq \nabla f_l(x_{l,k+1})$, which may destroy the gradient-tracking identity. Therefore, Step~(E2) redistributes the corresponding gradient-tracking error to the current out-neighbors of the departing node so that the tracking identity is preserved after the departure, as established in Lemma~\ref{lem2}. After Steps~(U1)--(U2), the departing nodes are identified and then processed sequentially. 
During this event-handling phase, we only require each departing node to have at least one available out-neighbor immediately before its departure, i.e. \(d_{l_s,k}^{\mathrm{out},(s-1)}\geq 1, s=1,\ldots,m_k,\) so that the correction term in Step (E2) can be transmitted. The intermediate graphs need not be strongly connected, but satisfy the degree bounds. After all departures and arrivals have been processed, the underlying communication layer is assumed to establish or remove links, when necessary, such that the resulting graph \(\mathcal G_{k+1}\) satisfies Assumption 2. The design of such a topology-management mechanism is separated from PP-OMAS; existing connectivity-maintenance methods such as \cite{wenjie} provide possible implementations.
PP-OMAS therefore requires an additional event-handling phase after Steps~(U1)--(U2): departing agents remain active long enough to compute and transmit their correction terms before leaving. Hence, the proposed method applies to graceful departures rather than abrupt failures.

After all departures, Step (S1) initializes arrivals sequentially. Each arriving node copies the decision variable of an available in-neighbor, either a retained node or a previously initialized arrival, and initializes its tracking variable using its own local gradient. This warm start reduces arrival mismatch and is consistent with the bounded-arrival condition below.

Stacking the state variables of all agents, we define
\(
\mathbf{x}_k = [x_{1,k}, x_{2,k}, \dots, x_{n_k,k}]^\top \in \mathbb{R}^{n_k \times p},
\)
the gradient tracking variable matrix
\(
\tilde{\mathbf{y}}_k = [\tilde{y}_{1,k}, \tilde{y}_{2,k}, \dots, \tilde{y}_{n_k,k}]^\top \in \mathbb{R}^{n_k \times p}
\)
as well as the gradient correction variable matrix
\(
\mathbf{y}_k = [y_{1,k}, y_{2,k}, \dots, y_{n_k,k}]^\top \in \mathbb{R}^{n_k \times p}.
\)
The matrix representation of the local gradient information is given by
\(
\nabla F_k(\mathbf{x}_k) = [\nabla f_1(x_{1,k}), \dots, \nabla f_{n_k}(x_{n_k,k})]^\top \in \mathbb{R}^{n_k \times p}.
\)
\begin{rem}
When $\mathcal{V}_{k+1}=\mathcal{V}_k$, i.e., no
agents join or leave, PP-OMAS reduces to the standard push--pull algorithm
for static MAS as in~\cite{pu2020pushpull}:
\begin{equation}\label{eq:pushpull-static}
    \begin{aligned}
        x_{i,k+1}&=
        \textstyle\sum_{j=1}^n R_{ij,k}\,(x_{j,k}-\alpha_j y_{j,k}),\\
        y_{i,k+1}&=\textstyle\sum_{j=1}^n C_{ij,k}\,y_{j,k}
        +\nabla f_i(x_{i,k+1})-\nabla f_i(x_{i,k}),
    \end{aligned}
\end{equation}
where $\bm{\alpha}=\mathrm{diag}\{\alpha_1,\alpha_2,\ldots,\alpha_n\}$ is a
nonnegative diagonal stepsize matrix, 
$\mathbf{R}_k=[R_{ij,k}] \in \mathbb{R}^{n_k\times n_k}$ is a graph-based
row-stochastic matrix, and 
$\mathbf{C}_k=[C_{ij,k}] \in \mathbb{R}^{n_k\times n_k}$ is a graph-based
column-stochastic matrix. In our setting, we choose
\(
    \mathbf{R}_k = \bigl(D_{k}^{\mathrm{in}}+\mathbf{I}_{n_k}\bigr)^{-1}
    (\mathcal{A}_k+\mathbf{I}_{n_k}),
    \mathbf{C}_k =(\mathcal{A}_k+\mathbf{I}_{n_k})
    \bigl(D_{k}^{\mathrm{out}}+\mathbf{I}_{n_k}\bigr)^{-1},
\)
where $\mathbf{I}_{n_k}$ denotes the $n_k\times n_k$ identity matrix,
and $D_{k}^{\mathrm{in}}$ and $D_{k}^{\mathrm{out}}$ are the in- and
out-degree diagonal matrices associated with the adjacency matrix $A_k$.
With this construction, $\mathbf{R}_k$ and $\mathbf{C}_k$ satisfy
$\mathbf{R}_k\mathbf{1}=\mathbf{1}$ and
$\mathbf{1}^\top\mathbf{C}_k=\mathbf{1}^\top$.
\end{rem}
\begin{asum}\label{ass2}
    Each $f_i$ is $\mu$-strongly convex and its gradient
is $L$-Lipschitz continuous.
\end{asum}
Consequently, the global objective \(f_k\) in (1) is also \(\mu\)-strongly convex and has an \(L\)-Lipschitz continuous gradient for all \(k\).
\begin{asum}[Admissible Graph Evolution]
For every $k$, the communication graph $\mathcal G_k$ is strongly
connected. Moreover, there exists a constant $\Delta\geq 1$ such that
$d_{i,k}^{\rm in}\leq\Delta$ and
$d_{i,k}^{\rm out}\leq\Delta$ for all $i\in\mathcal V_k$ and all $k$.
\end{asum}
\begin{lemma}\label{lem1}(see Lemma 1 in \cite{pu2020pushpull})
    Under the strong-connectivity condition in Assumption 2, let \( w_k^\top \) be the left eigenvector of \( \mathbf{R}_k \) associated with eigenvalue $1$, and \( v_k \) be the right eigenvector of \( \mathbf{C}_k \) corresponding to the same eigenvalue, i.e., $w_k^\top\mathbf{R}_k=w_k^\top,\mathbf{C}_kv_k=v_k$. These eigenvectors are normalized such that $w_k^\top \mathbf{1} =n_k,\mathbf{1}^\top v_k =n_k$, and $w_k^\top v_k > 0$. 
\end{lemma}

We define the Perron
averaging matrices
    $J_{R,k}
    =
    \frac{1}{n_k}
    \mathbf 1_{n_k}w_k^\top,
    J_{C,k}
    =
    \frac{1}{n_k}
    v_k\mathbf 1_{n_k}^\top$,
and the corresponding disagreement matrices
    $P_{R,k}=I_{n_k}-J_{R,k},
    P_{C,k}=I_{n_k}-J_{C,k}$.
Then
    $J_{R,k}^2=J_{R,k},
    J_{C,k}^2=J_{C,k}$,
as well as
    $J_{R,k}R_k
    =
    R_kJ_{R,k}
    =
    J_{R,k},
    J_{C,k}C_k
    =
    C_kJ_{C,k}
    =
    J_{C,k}$.
Furthermore, we define the global weighted averages 
$
\bar{x}_k := \frac{1}{n_k} w_k^\top \mathbf{x}_k$,
 $\bar{y}_k := \frac{1}{n_k} \mathbf{1}^\top \mathbf{y}_k.
$
Consequently,
    $J_{R,k}x_k
    =
    \mathbf 1_{n_k}\bar x_k,
    J_{C,k}y_k
    =
    v_k\bar y_k$.

    At each iteration $k$, each agent first updates its state based $\mathcal{G}_k$, and then do nodes arrive or depart. Concretely, at time $k+1$, the average state computed using the topology $\mathcal{G}_k$ is written as $\bar{x}_{k+1}|_{\mathcal{V}_k} (
\bar{y}_{k+1}|_{\mathcal{V}_k} =\frac{1}{n_k}\mathbf{1}_{n_k}^{\top}\tilde{\mathbf{y}}_{k+1})$, and once the topology has changed, the resulting state is $\bar{x}_{k+1}|_{\mathcal{V}_{k+1}}$ (simply as $\bar{x}_{k+1}$).

\begin{lemma}\label{lem2}[Gradient Consistency Invariance]
Under the iterative updates of Algorithm~\ref{al1}, the following holds for all time steps $k$
\begin{equation}\label{eq3}
    \tfrac{1}{n_k}\mathbf{1}^\top \mathbf{y}_k = \tfrac{1}{n_k}\mathbf{1}^\top \nabla F_k(\mathbf{x}_k).
\end{equation}
That is, the average of $\mathbf{y}_k$ corresponding to nodes  connected to the network at time $k$ is always equal to the average of the corresponding gradients at time $k$.
\end{lemma}
\begin{proof}

The lemma is proved by induction. If node arrivals and departures
occur in the same interval $(k,k+1]$, Algorithm~1 processes the
departures first and then initializes the arriving nodes. Hence, it
suffices to verify that the gradient-tracking identity is preserved
under the regular update, sequential node departures, and node
arrivals.

Initial Moment: Since the initialization \(y_{i,0}=\nabla f_i(x_{i,0})\), the conclusion holds for $k=0$.

Inductive Hypothesis: Suppose that at time step $k$, for the active nodes $\mathcal{V}_k$,
\(
\frac{1}{n_k}\sum_{i\in\mathcal{V}_k} y_{i,k} = \frac{1}{n_k}\sum_{i\in\mathcal{V}_k} \nabla f_i(x_{i,k})
\) holds.
We will prove that the equality remains true at time step $k+1$, regardless of whether nodes leave or join.

Case I: No Node Changes. When $\mathcal{V}_{k+1}=\mathcal{V}_k$, the PP-OMAS reduces to push-pull, the equality continues to hold.

Case II: Node Departures. 
Suppose that between time steps $k$ and $k+1$, multiple nodes
leave the system sequentially.
By the inductive hypothesis and the column-stochasticity of \(\mathbf C_k\), summing Step~(U2),
we have
\(
\sum_{i\in\mathcal V_k^{(0)}}y_{i,k+1}^{(0)}
=
\sum_{i\in\mathcal V_k^{(0)}}\nabla f_i(x_{i,k+1})
\).
We show that this equality is preserved after each departure. Corrections received by nodes departing later are included in
$y_{l_s,k+1}^{(s-1)}$ and hence in $\delta_{l_s,k+1}^{(s)}$.
Suppose that after the $(s-1)$-th departure,
\(
\sum_{i\in\mathcal V_k^{(s-1)}}y_{i,k+1}^{(s-1)}
=
\sum_{i\in\mathcal V_k^{(s-1)}}
\nabla f_i(x_{i,k+1}).
\)
Since \(d_{l_s,k}^{\rm out,(s-1)}\ge1\), the correction is uniformly distributed to its current
out-neighbors,
\[
\textstyle\sum_{j\in\mathcal N_{l_s,k}^{\rm out,(s-1)}}
\tfrac{1}{d_{l_s,k}^{\rm out,(s-1)}}
\delta_{l_s,k+1}^{(s)}
=
\delta_{l_s,k+1}^{(s)}.
\]
Hence, using Step~(E2),
\begin{align*}
\textstyle\sum_{i\in\mathcal V_k^{(s)}}y_{i,k+1}^{(s)}
&=
\textstyle\sum_{i\in\mathcal V_k^{(s-1)}}y_{i,k+1}^{(s-1)}
-y_{l_s,k+1}^{(s-1)}
-\delta_{l_s,k+1}^{(s)}\\
&=
\textstyle\sum_{i\in\mathcal V_k^{(s-1)}}
\nabla f_i(x_{i,k+1})
-\nabla f_{l_s}(x_{l_s,k+1})\\
&=
\textstyle\sum_{i\in\mathcal V_k^{(s)}}
\nabla f_i(x_{i,k+1}).
\end{align*}
Therefore, the gradient-tracking equality is preserved after
each departure. After all $m_k$ departing nodes have been
processed, $\mathcal V_k^{(m_k)}=\mathcal V_k^R$ and
$y_{i,k+1}=y_{i,k+1}^{(m_k)}$, yielding
\(
\sum_{i\in\mathcal V_k^R}y_{i,k+1}
=
\sum_{i\in\mathcal V_k^R}\nabla f_i(x_{i,k+1}).
\)

Case III: Node Joins. 
After all possible node departures
have been processed, the active node set before the arrivals is
$\mathcal V_k^R$. From Case~I or Case~II, we have
\(
\sum_{i\in\mathcal V_k^R} y_{i,k+1}
=
\sum_{i\in\mathcal V_k^R}\nabla f_i(x_{i,k+1}).
\)
Since the warm start for each new node $l\in\mathcal V_k^A$ and 
$\mathcal V_{k+1}=\mathcal V_k^R\cup\mathcal V_k^A$,
we obtain
\begin{align*}
\textstyle\sum_{i\in\mathcal V_{k+1}}y_{i,k+1}
&=
\textstyle\sum_{i\in\mathcal V_k^R}y_{i,k+1}
+
\textstyle\sum_{l\in\mathcal V_k^A}\nabla f_l(x_{l,k+1})\\
&=
\textstyle\sum_{i\in\mathcal V_k^R}\nabla f_i(x_{i,k+1})
+
\textstyle\sum_{l\in\mathcal V_k^A}\nabla f_l(x_{l,k+1})\\
&=
\textstyle\sum_{i\in\mathcal V_{k+1}}\nabla f_i(x_{i,k+1}).
\end{align*}
Dividing by $n_{k+1}$ yields
$$
\tfrac{1}{n_{k+1}}\textstyle\sum_{i\in\mathcal{V}_{k+1}} y_{i,k+1} = \tfrac{1}{n_{k+1}}\textstyle\sum_{i\in\mathcal{V}_{k+1}} \nabla f_i(x_{i,k+1}).
$$
Thus, the property holds when new nodes join.

In summary, (\ref{eq3}) holds for all time steps $k$.
\end{proof}

\section{Convergence Analysis}\label{IV}
In this section, we establish the convergence properties of PP-OMAS by separating each iteration into two stages: the regular push-pull update over a fixed active graph and the subsequent open event. 
\subsection{Error Metrics and Regular-Step Comparison}
\begin{Definition}\cite{pu2020pushpull}
Given an arbitrary vector norm $\|\cdot\|$ on $\mathbb{R}^n$,
for any $\mathbf{x}\in\mathbb{R}^{n\times p}$, define
\(
\|\mathbf{x}\|
:=
\left\|
\left[
\|\mathbf{x}^{(1)}\|,\ldots,
\|\mathbf{x}^{(p)}\|
\right]
\right\|_2,
\)
where $\mathbf{x}^{(1)},\ldots,\mathbf{x}^{(p)}\in\mathbb{R}^n$
are the columns of $\mathbf{x}$, and $\|\cdot\|_2$ denotes
the Euclidean norm.
\end{Definition}
For each fixed active graph $\mathcal{G}_k$, the push-pull analysis in \cite{pu2020pushpull} guarantees graph-dependent norms $\|\cdot\|_{\mathbf{R}_k}$ and
$\|\cdot\|_{\mathbf{C}_k}$ such that $\sigma_{\mathbf{R}_k}=\|\mathbf{R}_k - \frac{1}{n_k}  \mathbf{1}_{n_k}w_k^\top\|_{\mathbf{R}_k}<1$ and $\sigma_{\mathbf{C}_k}=\|\mathbf{C}_k - \frac{1}{n_k} v_k \mathbf{1}_{n_k}^\top\|_{\mathbf{C}_k}<1$. 
\begin{asum}[Uniform Graph Regularity]
The graph-dependent norms $\|\cdot\|_{\mathbf R_k}$ and
$\|\cdot\|_{\mathbf C_k}$ can be chosen such that
\(
\sigma_R:=\sup_{k\geq0}\sigma_{R,k}<1,
\sigma_C:=\sup_{k\geq0}\sigma_{C,k}<1.
\)
Moreover, there exist constants
$c_w,c_v,\underline c_R,\bar c_R,\underline c_C,\bar c_C>0$, uniformly valid over the
admissible graph sequence, such that
\(
\|w_k\|_2\leq c_w\sqrt{n_k},
\|v_k\|_2\leq c_v\sqrt{n_k},
\)
and, for every compatible matrix $Z$,
\(
\underline c_R\|Z\|_F
\leq
\|Z\|_{\mathbf R_k}
\leq
\bar c_R\|Z\|_F,
\underline c_C\|Z\|_F
\leq
\|Z\|_{\mathbf C_k}
\leq
\bar c_C\|Z\|_F .
\)
\end{asum}
\begin{rem}
Assumption 3 imposes relatively strong uniform regularity conditions on the admissible graph sequence, which are sufficient for the convergence analysis but are not implied by strong connectivity alone. Nevertheless, these conditions can be satisfied by time-varying networks. For example, if the communication graphs belong to a finite family of strongly connected directed and unbalanced graphs with different numbers of agents, the contraction factors, Perron-vector bounds, and norm-equivalence constants can be chosen uniformly over this family. A finite population bound may exist, but its numerical value is not required in the analysis.
\end{rem}
    \begin{lemma}\label{lem:Rnorm-degree}
Under Assumption~2 and the definition of
$\mathbf R_k$, the following bounds hold for all $k$:
$\|\mathbf R_k\|_2 \le \sqrt{1+\Delta}$ and
$\|\mathbf R_k-\mathbf I\|_2 \le \sqrt{2(1+\Delta)}$.
\end{lemma}
\begin{proof}
Since $\mathbf R_k$ is row-stochastic, $\|\mathbf R_k\|_\infty=1$.
For any column $j$, the column sum satisfies
\(
\textstyle\sum_{i} (\mathbf R_k)_{ij}
= (\mathbf R_k)_{jj} + \textstyle\sum_{\,(j,i)\in\mathcal E_k} \tfrac{1}{d^{\mathrm{in}}_{i,k}+1}
\le 1 + d^{\mathrm{out}}_{j,k} \le 1+\Delta,
\)
hence $\|\mathbf R_k\|_1\le 1+\Delta$ and therefore
$\|\mathbf R_k\|_2\le \sqrt{\|\mathbf R_k\|_1\|\mathbf R_k\|_\infty}\le\sqrt{1+\Delta}$.
For $\mathbf R_k-\mathbf I$, the $i$th row has diagonal entry
$-\tfrac{d^{\mathrm{in}}_{i,k}}{d^{\mathrm{in}}_{i,k}+1}$ and
$d^{\mathrm{in}}_{i,k}$ off-diagonal entries equal to
$\tfrac{1}{d^{\mathrm{in}}_{i,k}+1}$, thus its absolute row sum is
\(
\frac{d^{\mathrm{in}}_{i,k}}{d^{\mathrm{in}}_{i,k}+1} +
d^{\mathrm{in}}_{i,k}\frac{1}{d^{\mathrm{in}}_{i,k}+1}
= \frac{2d^{\mathrm{in}}_{i,k}}{d^{\mathrm{in}}_{i,k}+1} <2,
\)
so $\|\mathbf R_k-\mathbf I\|_\infty<2$.
Similarly, for any column $j$,
\(
\sum_i |(\mathbf R_k-\mathbf I)_{ij}|
\le |1-(\mathbf R_k)_{jj}| + \textstyle\sum_{\,(j,i)\in\mathcal E_k} (\mathbf R_k)_{ij}
\le 1 + \Delta.
\)
Therefore,
\(
\|\mathbf R_k-\mathbf I\|_2
\le \sqrt{\|\mathbf R_k-\mathbf I\|_1\|\mathbf R_k-\mathbf I\|_\infty}
\le \sqrt{2(1+\Delta)}.
\)
\end{proof}
        
Using the above graph-dependent norms, we introduce the normalized error vectors before and immediately after the regular push--pull update as $X_k := \big[ \|\bar{x}_k - x_k^*\|_2 \;, \frac{1}{\sqrt{n_k}}\|\mathbf{x}_k - \mathbf{1}\bar{x}_k\|_{\mathbf{R}_k} \;, \frac{1}{\sqrt{n_k}}\|\mathbf{y}_k - v_k \bar{y}_k\|_{\mathbf{C}_k} \big]^\top$, $\widetilde X_{k+1}
    :=
    \big[
        \|\bar{x}_{k+1}|_{\mathcal{V}_k}-x_k^*\|_2\;,
        \frac{1}{\sqrt{n_k}}
        \|\mathbf{x}_{k+1}|_{\mathcal{V}_k}
        -\mathbf{1}\bar{x}_{k+1}|_{\mathcal{V}_k}\|_{\mathbf{R}_k}\;,
        \frac{1}{\sqrt{n_k}}
        \|\widetilde{\mathbf{y}}_{k+1}
        -v_k\bar{y}_{k+1}|_{\mathcal{V}_k}\|_{\mathbf{C}_k}
    \big]^\top.$ Here, \(\widetilde X_{k+1}\) is evaluated on the unchanged active set \(\mathcal V_k\), before the open event from \(\mathcal V_k\) to \(\mathcal V_{k+1}\).

The following lemma provides a uniform comparison bound for the regular push-pull stage.
\begin{lemma}\label{lem:uniform_pushpull}
Suppose that Assumptions 1–3 hold. Let
\(
D_k:=\operatorname{diag}
\left\{
1,\frac{1}{\sqrt{n_k}},\frac{1}{\sqrt{n_k}}
\right\}, \widehat\alpha
:=
\sup_{k\ge0}\max_{i\in\mathcal V_k}\alpha_i,
\)
If the effective stepsize
\(
\alpha_k'
:=
\frac{1}{n_k}w_k^\top\boldsymbol{\alpha}v_k
\)
satisfies
\(
M\widehat\alpha\le \alpha_k'\le 2/(\mu+L)
\) for some $M>0$,
then there exists a $k$-independent nonnegative matrix
$A\in\mathbb R_+^{3\times3}$ such that
\(
\widetilde X_{k+1}\preceq AX_k.
\)
\end{lemma}
\begin{proof}
During Steps (U1)--(U2), the active node set and the communication
graph remain fixed as $\mathcal V_k$ and $\mathcal G_k$, respectively.
Hence, by Lemma~7 in \cite{pu2020pushpull}, under the condition of $\alpha_k'$,
    $D_k^{-1}\widetilde X_{k+1}
    \preceq
    A_kD_k^{-1}X_k$,
where $A_k$ is the transition matrix associated with the current graph
$\mathcal G_k$. Therefore,
    $\widetilde X_{k+1}
    \preceq
    \widehat A_kX_k$ with 
    $\widehat A_k:=D_kA_kD_k^{-1}$.

Moreover,
\(
c_{0,k}
:=
\|
I-\frac{1}{n_k}v_k\mathbf1^\top
\|_{\mathbf C_k}
\le
c_0
:=
\frac{\bar c_C}{\underline c_C}(1+c_v)
\). Together with Lemma~\ref{lem:Rnorm-degree} and the uniform norm equivalence bounds, every entry of $\widehat A_k$ is
bounded by the corresponding entry of the $k$-independent matrix
$A$, whose three rows are
\begin{align*}
A_{1,:}
&\!=\!
[
1-M\widehat\alpha\mu,
\;
\widehat\alpha \tfrac{c_wc_v}{\underline c_R}L,
\;
\widehat\alpha \tfrac{c_w}{\underline c_C}
],\\
A_{2,:}
&\!=\!
[
\widehat\alpha\sigma_R\bar c_Rc_vL,
\;
\sigma_R
\left(1+\widehat\alpha\tfrac{\bar c_Rc_v}{\underline c_R}L\right),
\;
\widehat\alpha\sigma_R
\tfrac{\bar c_R}{\underline c_C}
],\\
A_{3,:}
&\!=\!
[
\widehat\alpha c_0\bar c_C
Uc_vL^2,
\tfrac{c_0\bar c_C}{\underline c_R}L
(
\sqrt{2}U
\!+\!
\widehat\alpha Uc_vL
),
\sigma_C\!+\!
\widehat\alpha \tfrac{c_0\bar c_C}{\underline c_C}
UL
],
\end{align*}
where $U=\sqrt{1+\Delta}$. Thus, $\widehat A_k\preceq A$ for all $k$, and hence
\(
    \widetilde X_{k+1}\preceq AX_k.
\)
\end{proof}
\subsection{Open-Event Regularity and Convergence Notion}
An open event may change the optimizer, introduce new states, and shift the aggregation centers. We next characterize the perturbations introduced by changes in the active set. 
\begin{Definition}\label{def2}[Bounded Variation of Optimal Solution]
    An optimal solution sequence $\{x_k^*\}$ is said to have bounded variation if there exists a constant $B_1\geq0$ such that $\|x_{k+1}^*-x_k^*\|_2\leq B_1$ for all $k\in\mathbb{Z}_{+}.$
\end{Definition}
Definition~\ref{def2} is a standard bounded-drift condition in online/time-varying optimization, ensuring that the optimizer sequence $\{x_k^*\}$ evolves slowly enough to remain trackable. This condition is fundamental to time-varying analysis, and $B_1$ is generally affected by the discrepancy between the local minimizers of arriving or departing agents and the current global optimizer.
\begin{Definition}\label{def3}[Bounded Arrival Process]
The arrival process is said to be bounded if there exists a constant
$B_2\geq0$ such that, for all $k$,
\begin{align*}
    \left\|
    \mathbf{x}_{k+1}|_{\mathcal V_k^A}
    -
    \mathbf{1}\bar{x}_{k+1}
    \right\|_F
    &\leq \sqrt{n_{k+1}}B_2,\\
    \left\|
    \mathbf{y}_{k+1}|_{\mathcal V_k^A}
    -
    v_{k+1}|_{\mathcal V_k^A}\bar{y}_{k+1}
    \right\|_F
    &\leq \sqrt{n_{k+1}}B_2.
\end{align*}
\end{Definition}
Definition~\ref{def3} requires newly arriving agents to remain sufficiently close to the network aggregate at the joining time. The warm start in Step~(S1) helps reduce this mismatch. In addition, the bounded-arrival property depends on the heterogeneity of the local objective functions and the network aggregation weights. For a fixed initialization mismatch, a larger gradient Lipschitz constant \(L\) may yield a larger upper bound on the arrival-induced gradient mismatch.

\begin{Definition}\label{def4}[Bounded Aggregate Shift]
The aggregate terms are said to have bounded shifts if there exists
a constant $B_3\geq0$ such that, for all $k$,
\begin{align*}
    \left\|
    \bar{x}_{k+1}|_{\mathcal V_k}
    -
    \bar{x}_{k+1}
    \right\|_2
    &\leq B_3,\\
    \left\|
    v_k|_{\mathcal V_k^R}
    \bar{y}_{k+1}|_{\mathcal V_k}
    -
    v_{k+1}|_{\mathcal V_k^R}
    \bar{y}_{k+1}
    \right\|_F
    &\leq \sqrt{n_{k+1}}B_3.
\end{align*}
\end{Definition}
Definition~\ref{def4} bounds the variation of the network's weighted aggregate across membership changes, thereby preventing abrupt shifts of the aggregation anchor caused by switching. The constant $B_3$ is mainly affected by the variation of the Perron weights and the heterogeneity between the newly introduced local objective functions and the existing aggregate objective.

Based on the above quantities, we impose the following regularity conditions on the open-network evolution.
\begin{asum}\label{ass4}
    Under the open MAS setting, for every $k$, the following conditions are satisfied

    a) The optimal solutions sequence has a bounded variation;

    b) The OMAS has a bounded arrival process;

    c) $\{\mathbf{x}_k\}$ and $\{\mathbf{y}_k\}$ have bounded average shift;

    d)  $n_{k+1}\geq\beta n_k$ for all $k$ with \(\beta>
\max\{
(\frac{\bar c_R\sigma_R}{\underline c_R})^2,
(\frac{\bar c_C\sigma_C}{\underline c_C})^2
\}\). 
\end{asum}
\begin{rem}
Assumption \ref{ass4} a)--c) collectively bound the perturbation injected by open-network operations. These conditions are reasonable when the local objectives exhibit moderate heterogeneity, arriving agents are warm-started, and the network does not vary too aggressively; we emphasize that they are sufficient conditions for our analysis. For numerical diagnostics, these quantities can be evaluated over a finite simulation horizon and their observed maxima reported. Similar aggregate-variation requirements appear in \cite{open2025}, while \cite{Deplan2025} considers restrictions on population variation.
    Assumption 4(d) imposes a lower bound on the ratio \(\frac{n_{k+1}}{n_k}\), thereby limiting the population shrinkage relative to the contraction capability of the push–pull dynamics. Since \(s_R\) and \(s_C\) are inversely proportional to \(\sqrt{\beta}\), a larger \(\beta\) strengthens the contraction of the comparison system while imposing a more restrictive condition on the network-size evolution. Hence, \(\beta\) characterizes the trade-off between admissible population variation and convergence performance. Assumptions 4(c) and 4(d) impose complementary requirements: the former controls the perturbations injected by open events, whereas the latter controls their propagation through the error comparison system.
\end{rem}
Define
\(
    s_R:=\frac{\bar c_R}{\underline c_R\sqrt{\beta}},
    s_C:=\frac{\bar c_C}{\underline c_C\sqrt{\beta}} .
\) Then \(s_R\sigma_R<1,s_C\sigma_C<1.\)
To state the convergence result under persistent open-network perturbations, we introduce the following notion.
Let
\(
e_k:=\frac{1}{\sqrt{n_k}}
\left\|\mathbf{x}_k-\mathbf{1}x_k^*\right\|_{\mathbf{R}_k}.
\)
\begin{Definition}\label{def:open_linear}[Open Linear Bounded Convergence]
An open MAS algorithm is said to achieve open linear bounded convergence if there exist
$C>0$, $\gamma\in(0,1)$, and $R_\infty\ge0$ such that
\(
e_k\le C\gamma^kE_0+R_\infty,
\) where $E_0\ge0$ depends only on the initial condition.
Moreover, for any $R>R_\infty$, there exists a finite $T$ such that
\(
e_k<R, \forall k\ge T.
\)
\end{Definition}
\subsection{Main Convergence Result}


The quantities $B_1,B_2,B_3$ characterize the regular open-event variations specified above. The remaining perturbation is induced by the departure-compensation step. For each open event, define the departure-induced perturbation as
$B_{4,k}
:=
\frac{1}{\sqrt{n_{k+1}}}
\left\|
\mathbf y_{k+1}|_{\mathcal V_k^R}
-
\widetilde{\mathbf y}_{k+1}|_{\mathcal V_k^R}
\right\|_F$,
which measures the normalized tracking perturbation induced by
agent departures. Although the compensation step preserves the
gradient-tracking identity, it may perturb the individual tracking
variables.
From Algorithm 1, we have
$B_{4,k}
\le
\frac{1}{\sqrt{n_{k+1}}}
\sum_{s=1}^{m_k}
\left\|\delta_{l_s,k+1}^{(s)}\right\|_2$.
For example, if
$\|\delta_{l_s,k+1}^{(s)}\|_2\le D$
and $m_k\le\varphi\sqrt{n_{k+1}}$
for some constants $D,\varphi>0$, then
$B_{4,k}\le\varphi D$ for all $k$.
These provide sufficient conditions for the boundedness
of the departure-induced perturbation without requiring
a prescribed upper bound on the network size.
We require the normalized departure-induced
perturbation to remain uniformly bounded and define
$\bar B_4:=\sup_{k\ge0}B_{4,k}$,
and define $b_{\rm open,k}
:=
\begin{bmatrix}
B_1+B_3;
\bar c_R(B_2+B_3);
\bar c_C(B_2+B_3+ B_{4,k})
\end{bmatrix}$,
$\bar b_{\rm open}
:=
\begin{bmatrix}
B_1+B_3;
\bar c_R(B_2+B_3);
\bar c_C(B_2+B_3+\bar B_4)
\end{bmatrix}$. 

The following standard criterion will be used to verify the Schur stability of the comparison matrix in the proof of the main result.
\begin{lemma}\label{lem60}
    \cite{pu2018stoch} Given a nonnegative, irreducible matrix $\mathbf{M}=[m_{ij}]\in\mathbb{R}^{3\times3}$ with $m_{ii}<\lambda^*$ for some $\lambda^*>0$ for all $i=1,2,3.$ A necessary and sufficient condition for $\rho(\mathbf{M})<\lambda^{*}$ is $\det(\lambda^{*}\mathbf{I}-\mathbf{M})>0.$
\end{lemma}
We are now ready to state the main convergence result.
\begin{theorem}\label{th2}
Suppose that Assumptions~1-4 and the conditions of Lemma~4 hold,
and that $\bar B_4<\infty$. If
$\widehat\alpha
\!<\!
\min\{
\tfrac{(1-s_R\sigma_R)\underline c_R}
{2s_R\sigma_Rc_v\bar c_RL},
\;
\tfrac{(1-s_C\sigma_C)\underline c_C}
{2s_Cc_0\bar c_C\sqrt{1+\Delta}L},
\;
\tfrac{M\mu(1-s_R\sigma_R)(1-s_C\sigma_C)}{K}
\}$,
where $K$ is defined below, then PP-OMAS
achieves open linear bounded convergence. Specifically, there exist constants
$C_\gamma>0$ and $\gamma\in(0,1)$ such that
$e_k
\le
C
\gamma^k\|X_0\|_2
+
R_\infty$,
where $C=C_\gamma\sqrt{1+\bar c_R^2}$ and 
$R_\infty
:=
\frac{
C_\gamma\sqrt{1+\bar c_R^2}
}{
1-\gamma
}
\|\bar b_{\rm open}\|_2$.
Consequently, for any $R>R_\infty$, there exists a finite
$T$ such that
$e_k<R, \forall k\ge T$.
\end{theorem}

\begin{proof}
The proof consists of three steps. We first derive the error
transition induced by an open event and combine it with the regular
push--pull bound in Lemma~4. We then show that the resulting
comparison matrix is Schur stable. Finally, we establish the
linear bounded convergence in Definition~6.

We first consider the open-event transition. For the first error
component, by the triangle inequality and Definitions~3 and~5,
\begin{align}
&\|\bar x_{k+1}-x_{k+1}^*\|_2 \nonumber\\
\le&
\|\bar x_{k+1}|_{\mathcal V_k}-x_k^*\|_2
+\|\bar x_{k+1}|_{\mathcal V_k}-\bar x_{k+1}\|_2
+\|x_{k+1}^*-x_k^*\|_2 \nonumber\\
\le&
\widetilde X_{k+1,1}+B_1+B_3 .
\label{eq:open_comp1}
\end{align}

For the second disagreement, using $\mathcal V_k^R\subseteq\mathcal V_k$,
$|\mathcal V_k^R|\le n_{k+1}$, Definitions~4--5, the uniform
norm equivalence, and $n_{k+1}\ge\beta n_k$,
\begin{align}
&\tfrac{1}{\sqrt{n_{k+1}}}\|\mathbf{x}_{k+1} - \mathbf{1}\bar{x}_{k+1}\|_{\mathbf{R}_{k+1}}\nonumber\\
\le&
\tfrac{\bar c_R}{\sqrt{n_{k+1}}}
\Big(
\|\mathbf x_{k+1}|_{\mathcal V_k}
-\mathbf1\bar x_{k+1}|_{\mathcal V_k}\|_F
\nonumber\\[-1mm]
&+\sqrt{|\mathcal V_k^R|}
\|\bar x_{k+1}|_{\mathcal V_k}-\bar x_{k+1}\|_2
+\|\mathbf x_{k+1}|_{\mathcal V_k^A}
-\mathbf1\bar x_{k+1}\|_F
\Big)
\nonumber\\
\le&
\frac{\bar c_R}{\underline c_R}
\sqrt{\frac{n_k}{n_{k+1}}}\,
\widetilde X_{k+1,2}
+\bar c_R(B_2+B_3)
\nonumber\\
\le&
s_R\widetilde X_{k+1,2}
+\bar c_R(B_2+B_3).
\label{eq:open_comp2}
\end{align}

For the third disagreement, the surviving-agent term admits the
decomposition
\begin{align*}
&\mathbf y_{k+1}|_{\mathcal V_k^R}
-v_{k+1}|_{\mathcal V_k^R}\bar y_{k+1}\\
={}&
\widetilde{\mathbf y}_{k+1}|_{\mathcal V_k^R}
-v_k|_{\mathcal V_k^R}\bar y_{k+1}|_{\mathcal V_k}+
(
\mathbf y_{k+1}|_{\mathcal V_k^R}
-\widetilde{\mathbf y}_{k+1}|_{\mathcal V_k^R}
)\\
&+
(
v_k|_{\mathcal V_k^R}\bar y_{k+1}|_{\mathcal V_k}
-v_{k+1}|_{\mathcal V_k^R}\bar y_{k+1}
).
\end{align*}
Using Definitions~4,5, the definition of $B_{4,k}$, the uniform
norm equivalence, and $n_{k+1}\ge\beta n_k$, we obtain
\begin{equation}
X_{k+1,3}
\le
s_C\widetilde X_{k+1,3}
+\bar c_C(B_2+B_3+B_{4,k}).
\label{eq:open_comp3}
\end{equation}

Let
\(
    S:=\operatorname{diag}\{1,s_R,s_C\}.
\)
Then \eqref{eq:open_comp1}--\eqref{eq:open_comp3} yield
\(
    X_{k+1}
    \preceq
    S\widetilde X_{k+1}+b_{{\rm open},k}.
\)
Combining this inequality with Lemma~4 gives
\begin{equation}
    X_{k+1}
    \preceq
    \Gamma X_k+b_{{\rm open},k},
    \qquad
    \Gamma:=SA .
    \label{eq:Gamma_comp}
\end{equation}

We next show that $\rho(\Gamma)<1$. By Assumption~3 and 4(d), together with the definitions of \(s_R\) and \(s_C\), we have
\(
    s_R\sigma_R<1,
    s_C\sigma_C<1.
\)
Let $\Gamma=[\gamma_{ij}]$. \(
    1-\gamma_{11}
    =M\mu\widehat\alpha>0
\). 
Since the bound of $\widehat\alpha$, $\gamma_{22}=s_R\sigma_R(1+\widehat\alpha\tfrac{\bar c_Rc_v}{\underline c_R}L)\leq\frac{1+s_R\sigma_R}{2}<1$, $\gamma_{33}\leq\frac{1+s_C\sigma_C}{2}<1$.
Hence, $\gamma_{ii}<1$, $i=1,2,3$.

Expanding $\det(I-\Gamma)$ and collecting the second- and
third-order terms in $\widehat\alpha$ give
$\det(I-\Gamma)=\widehat\alpha\left[M\mu(1-s_R\sigma_R)(1-s_C\sigma_C)-K\widehat\alpha\right]
$,
where
\begin{align*}
    K=&L(M\mu+c_wc_vL)[(1-s_R\sigma_R)
s_Cc_0\tfrac{\bar c_C}{\underline c_C}\sqrt{1+\Delta}\nonumber\\
&+(1-s_C\sigma_C)
s_R\sigma_R\tfrac{\bar c_R}{\underline c_R}c_v +s_R\sigma_R\,s_Cc_0\tfrac{\bar c_C\bar c_R}{\underline c_C\underline c_R}
\sqrt{2(1+\Delta)}]
\end{align*}
To satisfy the second inequality of Lemma \ref{lem60}, we make the right side of the above inequality greater than 0. Setting $\hat{\alpha}<\frac{M\mu(1-s_R\sigma_R)(1-s_C\sigma_C)}{K}$, we have $\det(\mathbf{I}-\Gamma)>0$, and then $\rho(\Gamma)<1$ holds.

It remains to establish the claimed convergence bound. Iterating
\eqref{eq:Gamma_comp} gives
$X_k
\preceq
\Gamma^kX_0
+
\sum_{t=0}^{k-1}
\Gamma^{k-1-t}b_{{\rm open},t}$.
For any $\gamma\in(\rho(\Gamma),1)$, there exists
$C_\gamma>0$ such that
\(
    \|\Gamma^m\|_2
    \le
    C_\gamma\gamma^m.
\)
Moreover, $\bar B_4<\infty$ implies
$b_{{\rm open},k}\preceq\bar b_{\rm open}$. Therefore,
\begin{equation}
\|X_k\|_2
\le
C_\gamma\gamma^k\|X_0\|_2
+
\tfrac{C_\gamma}{1-\gamma}
\|\bar b_{\rm open}\|_2.
\label{eq:X_linear_bound}
\end{equation}

Finally, by the triangle inequality and the uniform norm
equivalence,
\begin{align}
e_k
&=
\tfrac{1}{\sqrt{n_k}}
\|\mathbf x_k-\mathbf1x_k^*\|_{\mathbf R_k}
\nonumber\\
&\le
\tfrac{1}{\sqrt{n_k}}
\|\mathbf x_k-\mathbf1\bar x_k\|_{\mathbf R_k}
+
\tfrac{1}{\sqrt{n_k}}
\|\mathbf1(\bar x_k-x_k^*)\|_{\mathbf R_k}
\nonumber\\
&\le
X_{k,2}+\bar c_RX_{k,1}
\le
\sqrt{1+\bar c_R^2}\,\|X_k\|_2 .
\label{eq:ek_Xk}
\end{align}
Combining \eqref{eq:X_linear_bound} and \eqref{eq:ek_Xk} yields
\(
e_k
\le
C
\gamma^k\|X_0\|_2
+
R_\infty,
\)
where $C=C_\gamma\sqrt{1+\bar c_R^2}$, 
\(
R_\infty
=
\frac{
C
}{
1-\gamma
}
\|\bar b_{\rm open}\|_2.
\)
Thus, Definition~6 holds with
$E_0=\|X_0\|_2\ge0$. Since $\gamma\in(0,1)$, for any
$R>R_\infty$, choose a nonnegative integer $T>
\frac{
\ln(\max\left\{1,\frac{CE_0}{R-R_\infty}\right\})
}{
\ln(1/\gamma)
}$ such that
$e_k<R$ for all $k\ge T$. This proves the open linear bounded
convergence of PP-OMAS.
\end{proof}
\begin{rem}
The admissible stepsize bound in Theorem~1 depends on the
condition number $\kappa=L/\mu$, the graph-related constants,
and the network-size ratio bound $\beta$. Under the remaining assumptions of Theorem 1, the sufficient condition \(\rho(\Gamma)<1\) can be checked numerically when valid uniform constants are available. Failure of this test does not imply divergence. A practical
parametrization is $\alpha_i=\omega_i/L$, where $\omega_i>0$
are chosen to satisfy the conditions of Theorem~1. Adaptive or local
stepsize rules are left for future work.
\end{rem}

\begin{rem}
At iteration $k$, the regular push--pull updates require
$O(|\mathcal E_k|p)$ computation and communication, while the
departure-compensation and arrival-initialization steps require
$O(p\sum_{s=1}^{m_k}d_{l_s,k}^{\rm out,(s-1)})$ and
$O(|\mathcal V_k^A|p)$ communication, respectively. By
Assumption~2,
$|\mathcal E_k|\leq\Delta n_k$ and
$\sum_{s=1}^{m_k}d_{l_s,k}^{\rm out,(s-1)}
\leq\Delta n_k$.
Therefore, the per-iteration communication complexity is
$O((n_k+|\mathcal V_k^A|)p)$.
\end{rem}

\begin{cor}
    When the topology is static, i.e., $\mathcal{G}_{k+1}=\mathcal{G}_k$ for all $k>0$, Algorithm \ref{al1} degenerates into a push-pull algorithm, and the convergence radius $R_\infty$ in Theorem~\ref{th2} becomes $0$.
\end{cor}
\section{Numerical Example}\label{V}
In this section, we evaluate the performance of PP-OMAS in a sensor fusion problem under time-varying network membership. 

Consider a network of $n_0\!=\!100$ sensor nodes collaboratively estimating $x\in\mathbb{R}^5$. The global optimization problem is
$\min_{x\in\mathbb{R}^5}
\frac{1}{n_k}\sum_{i\in V_k}
(
\|z_i-H_ix\|^2+10^{-3}\|x\|^2
)$,
where rows $H_i\in\mathbb{R}^{1\times5}$ are Gaussian and normalized to unit norm, $z_i\sim\mathcal N(0,0.1^2)$ is the noisy observation. $\mu=0.002$, $L=2.002$ and we use a constant stepsize $\alpha=0.2$ for all agents.

The communication topology is constructed as a directed proximity graph with outgoing and incoming link radii $1.5\sqrt{\ln (1+|\sin i|n)/n}$ and $0.75\sqrt{\ln (1+|\sin i|n)/n}$, respectively. The network evolves through probabilistic agent arrivals and departures. Specifically, during the growth stage (iteration 0-400), the removal and addition probabilities are $0.01$ and $0.3+0.6*300^{\mathrm{iteration}/400-1}$, respectively. During the decline stage, $p_{\mathrm{remove}}=0.4$ and $p_{\mathrm{add}}=0.1$. In the subsequent growth, stationary, and fluctuating stages, the corresponding probabilities are $(p_{\mathrm{add}},p_{\mathrm{remove}})=(0.7,0.1)$, $(0,0)$, and $(0.1,0.1)$, respectively. Arriving agents are initialized according to Algorithm 1, and the communication topology is maintained strongly connected at each regular update.
\begin{figure}[htbp]
    \centering
    \includegraphics[width=0.5\textwidth]{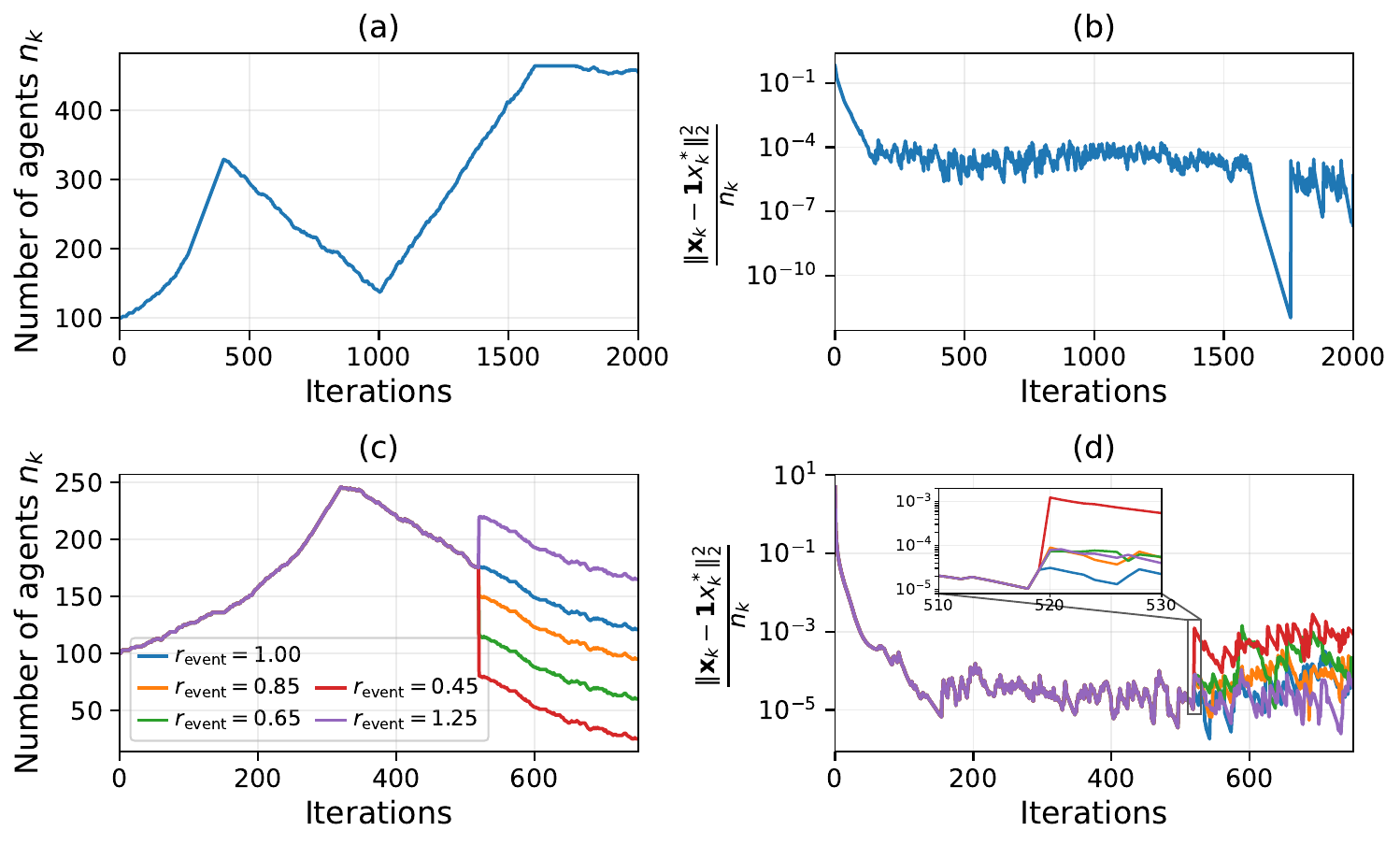}
    \caption{Population evolution and optimization performance of PP-OMAS. Top: (a) agent population under gradual network changes; (b) corresponding normalized optimization error. Bottom: (c) population evolution with an additional abrupt change at iteration $k=520$; (d) corresponding normalized optimization error for different one-step population ratios $r_{\mathrm{event}}$.}
    \label{fig:topology}
\end{figure}

We use
$\frac{1}{n_k}
\|\mathbf{x}_k-\mathbf{1}_{n_k}(x_k^*)^\top\|_2^2$
as the performance metric, which is uniformly equivalent
to $e_k^2$. Fig.~\ref{fig:topology}(a) illustrates the long-term evolution of the agent population through alternating growth, decline, stationary, and fluctuating stages. As shown in Fig.~\ref{fig:topology}(b), the error decreases rapidly and subsequently fluctuates under membership changes. During the stationary period, it decreases further as the algorithm reduces to standard push-pull on a fixed network. When arrivals and departures resume, the error exhibits bounded fluctuations.

To illustrate the effect of one-step population changes, we impose an additional population event at $k=520$ with $r_{\mathrm{event}}=n_{k+1}/n_k\in\{0.45,0.65,0.85,1.25\}$, alongside a baseline without abrupt changes. As shown in Fig.~\ref{fig:topology}(c) and (d), more severe population reductions generally lead to larger optimization errors.
\begin{figure}[htbp]
    \centering
    \includegraphics[width=0.42\textwidth]{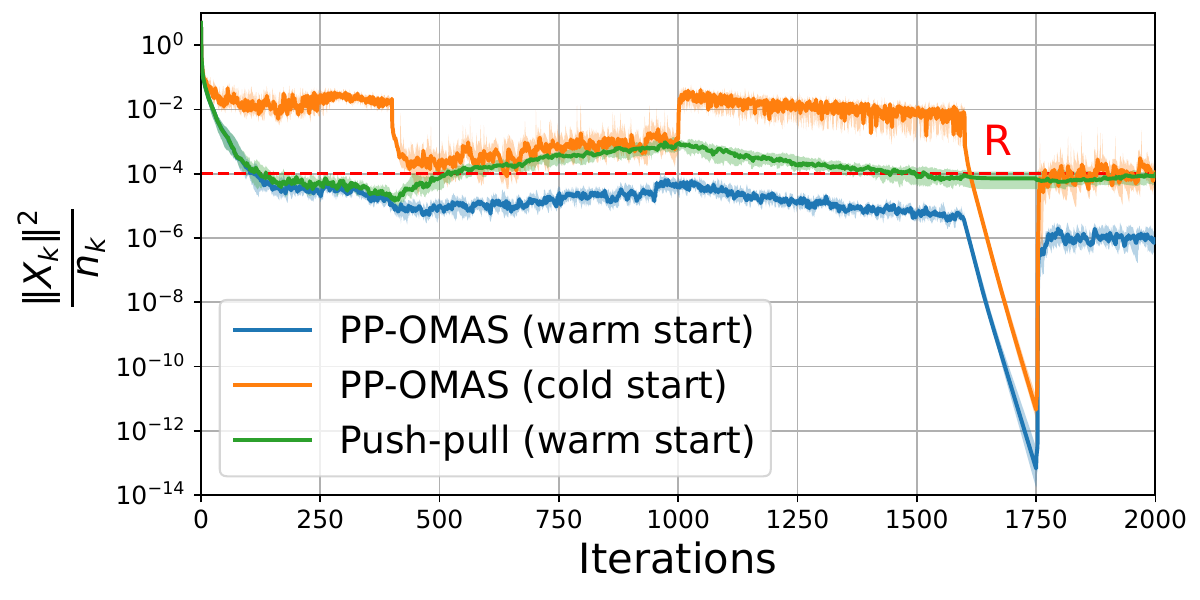}
    \caption{Ablation study of warm-start initialization and departure compensation in open MAS. PP-OMAS (warm) employs both mechanisms, PP-OMAS (cold) retains departure compensation without warm-start initialization, and Push-Pull (warm) employs warm-start initialization without departure compensation.}
    \label{comp}
\end{figure}

To illustrate the roles of warm-start initialization and departure compensation, Fig.~\ref{comp} compares PP-OMAS (warm), PP-OMAS (cold), and Push-Pull (warm). The first comparison highlights warm starts, while the second isolates departure compensation. Cold starts use independent $\mathcal N(0,I_5)$ decisions. Results use 20 paired runs sharing data, graphs, and events; Fig.~\ref{comp} reports medians and interquartile ranges. The normalized gradient-consistency residual
remains below $3.1\times10^{-16}$ for compensated variants, supporting the invariance in Lemma~2. 

The perturbation bounds are used in the analysis and are not required by the local updates.
 In Fig.~\ref{comp}, we set $R=10^{-4}$ as a reference tolerance to evaluate the numerical optimization accuracy, rather than as an explicitly computed theoretical convergence radius. The results illustrate that PP-OMAS with warm-start initialization and departure compensation achieves improved optimization accuracy under dynamic network membership.
\section{Conclusion}\label{VI}
This paper proposed PP-OMAS for distributed optimization in open multi-agent systems over directed unbalanced graphs. The algorithm combines warm-start initialization and departure compensation to accommodate membership changes while preserving gradient consistency. Through normalized error analysis, we established global linear convergence to a bounded neighborhood under the stated graph-regularity and open-event conditions. The convergence analysis does not use prescribed numerical upper bounds on the numbers of active, arriving, or departing agents, avoiding the need to specify these population bounds in advance. These results provide a conditional stability guarantee for directed unbalanced open multi-agent systems and offer a basis for extending the analysis to other distributed optimization algorithms with suitable aggregate invariance properties. Future work will investigate weaker graph-regularity conditions, recovery mechanisms for abrupt agent failures, and adaptive stepsize rules, together with broader numerical evaluation.

\end{document}